\documentclass[11pt,a4paper]{article}

\usepackage[T1]{fontenc}
\usepackage{lmodern}
\usepackage{amsmath,amssymb,amsthm,booktabs}
\ifdefined\pdfglyphtounicode
  \pdfglyphtounicode{parenleftbig}{0028}
  \pdfglyphtounicode{parenrightbig}{0029}
  \pdfglyphtounicode{parenleftBig}{0028}
  \pdfglyphtounicode{parenrightBig}{0029}
  \pdfglyphtounicode{parenleftbigg}{0028}
  \pdfglyphtounicode{parenrightbigg}{0029}
  \pdfglyphtounicode{parenleftBigg}{0028}
  \pdfglyphtounicode{parenrightBigg}{0029}
  \pdfglyphtounicode{summationtext}{2211}
  \pdfglyphtounicode{summationdisplay}{2211}
\fi
\usepackage[margin=23mm]{geometry}
\usepackage[expansion=false]{microtype}
\usepackage{tikz}
\usepackage[pdfencoding=auto]{hyperref}
\usepackage{bookmark}
\hypersetup{
  colorlinks=true,
  linkcolor=blue,
  citecolor=blue,
  urlcolor=blue,
  pdftitle={A counterexample to Tuza's saturation conjecture},
  pdfauthor={Yilin Pan, Mei Lu, Haixiang Zhang},
  pdfsubject={},
  pdfkeywords={}
}
\newtheorem{theorem}{Theorem}[section]
\newtheorem{lemma}[theorem]{Lemma}
\newtheorem{conj}[theorem]{Conjecture}
\numberwithin{equation}{section}
\DeclareMathOperator{\sat}{sat}
\DeclareMathOperator{\wt}{wt}

\AtBeginDocument{%
  \setlength{\abovedisplayskip}{6pt plus 2pt minus 2pt}%
  \setlength{\belowdisplayskip}{6pt plus 2pt minus 2pt}%
  \setlength{\abovedisplayshortskip}{0pt plus 2pt}%
  \setlength{\belowdisplayshortskip}{4pt plus 2pt minus 1pt}%
}

\title{\bf A counterexample to Tuza's saturation conjecture}
\author{%
  \setcounter{footnote}{1}%
  Yilin Pan\thanks{Email: \texttt{panyl21@mails.tsinghua.edu.cn}.}\qquad
  Mei Lu\thanks{Email: \texttt{lumei@tsinghua.edu.cn}.}\qquad
  \setcounter{footnote}{0}%
  Haixiang Zhang\thanks{Corresponding author. Email: \texttt{zhang-hx22@mails.tsinghua.edu.cn}.}\\[3pt]
  {\normalsize Department of Mathematical Sciences, Tsinghua University, Beijing 100084, China}}
\makeatletter
\renewcommand{\@maketitle}{%
  \begingroup\centering
  {\LARGE\bfseries \@title\par}%
  \ifx\@author\@empty\else\medskip{\large\@author\par}\fi
  \endgroup
  \medskip}
\makeatother
\date{}

\begin{document}
\maketitle

\begin{abstract}
Let $\sat(n,H)$ be the minimum number of edges in a maximal $H$-free graph on $n$ vertices. Tuza's conjecture asserts that $\sat(n,H)/n$ converges as $n\to\infty$ for every $H$ with an edge. We construct a $3$-connected graph $H$ on $111$ vertices for which $\sat(n,H)/n$ does not converge, disproving the conjecture.
\end{abstract}

\section{Introduction}
A graph $G$ is \emph{$H$-free} if it contains no copy of $H$, and \emph{$H$-saturated} if $G$ is $H$-free but $G+uv$ contains a copy of $H$ for every nonedge $uv$ of $G$. We write $F\subseteq G$ if $G$ contains a copy of $F$. In fact, each $H$-saturated graph $G$ is precisely a maximal $H$-free graph.

The saturation problem is a natural counterpart to the Tur\'{a}n problem. Given a graph $H$, the Tur\'{a}n number $\text{ex}(n,H)$ is the maximum number of edges over all maximal $H$-free graphs $G$ on $n$ vertices, while the \emph{saturation number} $\sat(n,H)$ is the minimum number of edges over all such graphs.

Erd\H{o}s, Hajnal and Moon~\cite{EHM} introduced the saturation problem by proving that $\sat(n,K_r)=(r-2)n-\binom{r-1}{2}$ for $n\ge r\ge2$. K\'aszonyi and Tuza~\cite{KT} showed that $\sat(n,H)=O_H(n)$ for every fixed graph $H$ with at least one edge. We have that for every such graph $H$, $\text{ex}(n,H)/\binom{n}{2}$ converges as $n\to \infty$, and Tuza's conjecture \cite{Tuza} asserts correspondingly as follows:
\begin{conj}\cite{Tuza}
	For every $H$ with at least one edge, there exists a constant $c_H$ such that
	$$\lim_{n\to\infty}\sat(n,H)/n=c_H.$$
\end{conj}
Calbet and Freschi~\cite{CF} confirmed a result of Truszczy\'nski and Tuza~\cite{TT} implying such convergence whenever $\liminf_{n\to\infty}\sat(n,H)/n<1$. For cycles, Chen~\cite{Chen} proved that $\sat(n,C_5)=\lceil 10(n-1)/7\rceil$ for $n\ge 21$, and Lan, Shi, Wang and Zhang~\cite{LSWZ} showed that $\sat(n,C_6)=4n/3+O(1)$.

For families of forbidden graphs, such convergence can fail. Pikhurko~\cite{P04} gave a counterexample with four graphs, and Kostochka and Pikhurko~\cite{REGS} found one with three. Chakraborti and Loh~\cite{CL} constructed infinitely many such families of three graphs, one for each $r\ge 4$. When $r\mid n$, disjoint copies of $K_r$ form a saturated graph with $(r-1)n/2$ edges. When $r\nmid n$, every saturated graph for the same family has at least $(r-1)n/2+n/r-O(1)$ edges.

In this paper, we show that a single forbidden graph suffices.

\begin{theorem}\label{thm:main}
There exists a $3$-connected graph $H$ on $111$ vertices such that
\[
 \liminf_{n\to\infty}\frac{\sat(n,H)}{n} =\frac{47}{2} <\frac{47}{2}+\frac{1}{58} \le\limsup_{n\to\infty}\frac{\sat(n,H)}{n}.
\]
\end{theorem}

A vertex is \emph{universal} if it is adjacent to every other vertex. For $n=10+28m$ with $m\ge 4$, we add ten universal vertices to $m$ disjoint copies of $K_{28}$. Three ways of deleting ten vertices from $H$, inspired by Chakraborti and Loh~\cite{CL}, allow us to rule out intersections and edges between the covering cliques in Lemma~\ref{lem:cover}. For $n\not\equiv10\pmod{28}$, analyzing equality in a local inequality of Cameron and Puleo~\cite{CP} yields a linear improvement on their lower bound.

\section{Construction and Embeddings}

\begin{figure}[htb]
\centering
\begin{tikzpicture}[x=1cm,y=1cm,font=\small,
  outer/.style={draw=black,rounded corners=3pt,line width=.55pt},
  inner/.style={draw=black!65,fill=black!9,rounded corners=2pt,line width=.45pt},
  heavyline/.style={line width=1.5pt,line cap=butt}]
  \draw[outer] (-5.3,1.05) rectangle (-1.5,2.2);
  \draw[outer] (1.5,1.05) rectangle (5.3,2.2);
  \draw[inner] (-3.18,1.22) rectangle (-1.68,2.03);
  \draw[inner] (1.68,1.22) rectangle (3.18,2.03);
  \node at (-4.22,1.625) {$A\setminus X$};
  \node at (4.22,1.625) {$B\setminus Y$};
  \node at (-2.76,1.625) {$X$};
  \node at (2.76,1.625) {$Y$};
  \draw[line width=.52pt] (-1.95,1.52) -- (1.95,1.52);
  \foreach \x/\lab in {-1.95/a,1.95/b}{
      \fill (\x,1.52) circle (1.6pt);
      \node[above,inner sep=3.1pt] at (\x,1.52) {$\lab$};
  }
  \draw[outer] (-4.18,-.84) rectangle (4.18,.38);
  \draw[inner] (-3.66,-.67) rectangle (-2.02,.01);
  \draw[inner] (2.02,-.67) rectangle (3.66,.01);
  \node at (-2.84,-.33) {$U$};
  \node at (2.84,-.33) {$W$};
  \node at (-.40,-.27) {$S$};
  \fill (.48,-.27) circle (1.55pt);
  \node[right,inner sep=2pt] at (.48,-.27) {$z$};
  \draw[heavyline] (-2.45,1.22) -- (-2.45,.38);
  \draw[heavyline] (2.45,1.22) -- (2.45,.38);
  \draw[outer] (-4.04,-2.25) rectangle (-1.64,-1.53);
  \draw[outer] (1.64,-2.25) rectangle (4.04,-1.53);
  \node at (-2.84,-1.89) {$C$};
  \node at (2.84,-1.89) {$D$};
  \draw[heavyline] (-2.84,-.67) -- (-2.84,-1.53);
  \draw[heavyline] (2.84,-.67) -- (2.84,-1.53);
\end{tikzpicture}
\caption{The graph $H$. Each outer rectangle represents a clique. Thick lines represent complete joins of $X$ and $Y$ with $S$, of $U$ with $C$, and of $W$ with $D$. The only edge between $A$ and $B$ is $ab$.}
\label{fig:H}
\end{figure}
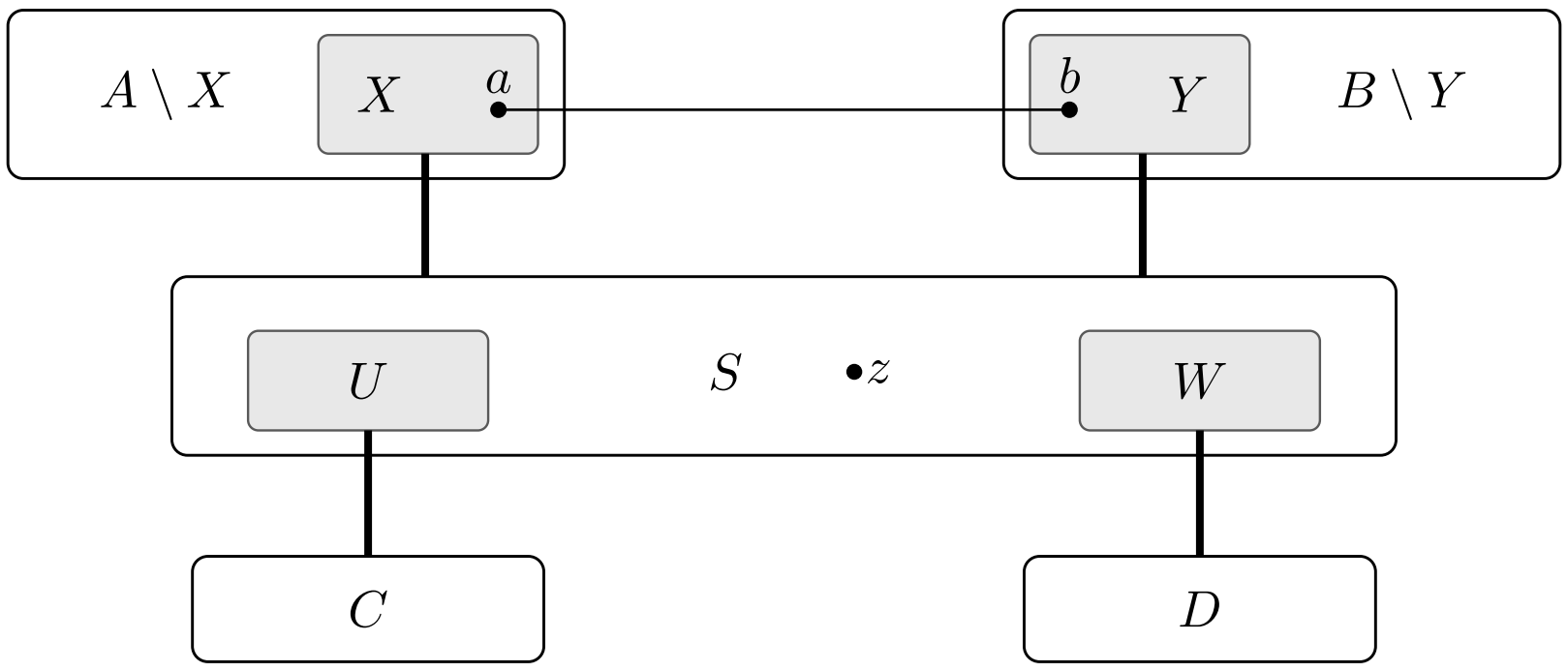

Now we construct the forbidden graph $H$. The vertex set of $H$ is the disjoint union of sets $A,B,C,D,S$ of orders $28,28,23,22,10$, respectively. Each of those sets induces a clique in $H$. Choose $a\in X\subset A$ and $b\in Y\subset B$ with $|X|=|Y|=3$. Partition $S=U\sqcup W\sqcup\{z\}$ with $|U|=5$ and $|W|=4$. Add $ab$, join $S$ completely to $X\cup Y$, and join $U$ and $W$ completely to $C$ and $D$, respectively. These are all the edges of $H$ (see Figure~\ref{fig:H}).

$H$ has order $111$. Deleting at most two vertices from $H$ leaves a vertex in each of $X,Y,U,W$. The remaining part of $S$ is connected, and each of the other four cliques still has an edge to it. Thus $H$ is $3$-connected.

The \emph{join} of two graphs \(G_1=(V_1,E_1)\) and \(G_2=(V_2,E_2)\), denoted by \(G_1 \vee G_2\), is defined as
\[
V(G_1 \vee G_2)=V_1 \cup V_2,\qquad
E(G_1 \vee G_2)=E_1 \cup E_2 \cup \{\{u,v\}: u\in V_1,\ v\in V_2\}.
\]
For $m\ge1$, let $J_m=K_{10}\vee mK_{28}$. More generally, if $P$ is a set of ten universal vertices of a graph $G$, then
\begin{equation}\label{eq:delete}
 H\subseteq G \quad\Longleftrightarrow\quad H-T\subseteq G-P \quad\text{for some }T\subseteq V(H),\ |T|=10.
\end{equation}
Given an embedding $f$ of $H$ in $G$, extend $f^{-1}(P)$ to a ten-element set $T$. Then $f$ embeds $H-T$ into $G-P$. Conversely, extend an embedding of $H-T$ in $G-P$ by any bijection from $T$ to $P$. This works since $P$ is a clique joined to all vertices of $G-P$.

\begin{lemma}\label{lem:delete}
For every set $T\subseteq V(H)$ with $|T|=10$, the largest component of $H-T$ has order greater than $28$.
\end{lemma}
\begin{proof}
If $T=S$, then $ab$ joins $A$ and $B$ into a component of order $56$. We may therefore assume that $S\setminus T\ne\emptyset$.

If both $X\setminus T$ and $Y\setminus T$ are nonempty, then $(A\cup B\cup S)\setminus T$ induces a connected subgraph of order at least $28+28+10-10=56$.

If $X\setminus T\ne\emptyset$ and $Y\subseteq T$ or $Y\setminus T\ne\emptyset$ and $X\subseteq T$, say $X\setminus T\ne\emptyset$ and $Y\subseteq T$, then at most $10-3=7$ vertices of $A\cup S$ lie in $T$. Thus $(A\cup S)\setminus T$ induces a connected subgraph of order at least $28+10-7=31$. 

Finally, if $X\cup Y\subseteq T$, then at most $10-6=4$ vertices of $C\cup S$ lie in $T$. Since $|U|=5$, some vertex of $U$ survives and joins $C\setminus T$ to $S\setminus T$. Hence $(C\cup S)\setminus T$ induces a connected subgraph of order at least $23+10-4=29$.
\end{proof}

\begin{lemma}\label{lem:cover}
Let $G$ be $H$-free and let $P$ be a set of ten universal vertices of $G$. Suppose that every vertex of $G-P$ belongs to a $28$-clique in $G-P$ and that at least three components of $G-P$ are copies of $K_{28}$. Then $G\cong J_m$ for some $m$.
\end{lemma}
\begin{proof}
Suppose there are two copies of $K_{28}$, say $M,N$, of $G-P$ such that they are intersect or are joined by an edge. Then there is a component of order greater than $28$ containing $M$ and $N$ in $G-P$. In particular, there are at least three components isomorphic to $K_{28}$ and disjoint from $V(M)\cup V(N)$, and denote three of them by $Q_1,Q_2,Q_3$. For each value of $j=|V(M)\cap V(N)|$, we give an embedding of $H-T$ in $G-P$ for a suitable ten-element set $T$.

If $j=0$, take $T=S$. Map $A,B$ onto $M,N$ with $ab$ mapped to an edge between them. Place $C,D$ in $Q_1$ and $Q_2$, respectively.

If $5\le j\le 27$, take $T=X\cup Y\cup W$. The set $C\cup U$ induces a $K_{28}$. Map it onto $M$ such that $U\subseteq V(M)\cap V(N)$. The neighbors of $z$ in $H-T$ are the five vertices of $U$, so we may send $z$ to any vertex of $V(N)\setminus V(M)$. The remaining components $A\setminus X$, $B\setminus Y$ and $D$ are cliques of orders $25,25,22$ and fit in $Q_1$, $Q_2$ and $Q_3$, respectively.

If $1\le j\le 4$, fix $u_0\in U$ and take $T=X\cup Y\cup(U\setminus\{u_0\})$. Map the $22+4+2=28$ vertices of $D\cup W\cup\{z,u_0\}$ onto $M$ such that $u_0\in V(M)\cap V(N)$. Since $M$ is a clique, it contains all required edges. In $H-T$ the only neighbor of $C$ outside $C$ is $u_0$. We can therefore map $C$ into $V(N)\setminus V(M)$, which has $28-j\ge 24$ vertices. Place $A\setminus X$ and $B\setminus Y$ in $Q_1$ and $Q_2$, respectively.

By \eqref{eq:delete}, each embedding yields a copy of $H$ in $G$, contrary to the assumption that $G$ is $H$-free. Thus the copies of $K_{28}$ in $G-P$ are pairwise disjoint, with no edges between them. Since they cover $G-P$, they are its components, and adjoining $P$ gives $J_m$.
\end{proof}

\section{Proof of Theorem~\ref{thm:main}}

Following Cameron and Puleo~\cite{CP}, define the \emph{weight} of an edge $ij\in E(H)$ by
\[
 \wt(ij)=\max\{d_H(i),d_H(j)\}+|N_H(i)\cap N_H(j)|.
\]
The second term is the \emph{codegree} of $i$ and $j$. For $v\in V(G)$, denote $N_H(v)=\{u\in V(H):uv\in E(H)\}$.

\begin{lemma}\label{lem:weight}
Every edge of $H$ has codegree at least $10$ and weight at least $48$. The unique edge of codegree $10$ is $ab$. Exactly $21$ edges have weight $48$, namely $ab$ and the edges $st$ with
\[
 s\in W\cup\{z\},\qquad t\in (X\setminus\{a\})\cup(Y\setminus\{b\}).
\]
\end{lemma}
\begin{proof}
Counting neighbors within and outside each of the five cliques gives:
\begin{center}
\begin{tabular}{@{}lc@{}}
\toprule
Location of $v$ & $d_H(v)$\\
\midrule
$\{a,b\}$ & $27+10+1=38$,\\
$(X\setminus\{a\})\cup(Y\setminus\{b\})$ & $27+10=37$,\\
$(A\setminus X)\cup(B\setminus Y)$ & $27$,\\
$C$ & $22+5=27$,\\
$D$ & $21+4=25$,\\
$U$ & $9+6+23=38$,\\
$W$ & $9+6+22=37$,\\
$\{z\}$ & $9+6=15$.\\
\bottomrule
\end{tabular}
\end{center}
Since $N_H(a)\cap N_H(b)=S$, $ab$ has codegree $10$ and $\wt(ab)=38+10=48$.

The sets $A,B,C\cup U,D\cup W$ induce cliques of orders $28,28,28,26$, respectively. Each edge within one of these cliques has at least $24$ common neighbors and weight at least $25+24=49$. For an edge within $S$, the other eight vertices of $S$ and all six vertices of $X\cup Y$ are common neighbors. At least one endpoint belongs to $U\cup W$, so the weight is at least $37+14=51$.

It remains to consider edges between $S$ and $X\cup Y$. For $s\in S$ and $t\in X$, the common neighbors are precisely
\[
 (S\setminus\{s\})\cup(X\setminus\{t\}),
\]
together with $b$ if $t=a$. Hence the codegree is $11$ for $t\ne a$ and $12$ for $t=a$. The maximum endpoint degree is at least $37$, with equality precisely when $t\ne a$ and $s\notin U$. Thus the weight is $48$ precisely in this last case. Interchanging the roles of $A,X,a$ and $B,Y,b$ gives the same conclusion on the other side. There are five choices for $s\in W\cup\{z\}$ and four choices for $t\in (X\setminus\{a\})\cup(Y\setminus\{b\})$. Including $ab$ gives $1+5\cdot 4=21$ edges.
\end{proof}

Let $G$ be an $n$-vertex $H$-saturated graph. For any nonedge $vw$, every copy of $H$ in $G+vw$ uses $vw$ since $G$ is $H$-free. Adding $vw$ preserves the common neighborhood of $v,w$. If $ij$ maps to $vw$, then
\begin{equation}\label{eq:pair}
 \begin{aligned}
 \max\{d_H(i),d_H(j)\}&\le \max\{d_G(v),d_G(w)\}+1,\\
 |N_H(i)\cap N_H(j)|&\le |N_G(v)\cap N_G(w)|.
 \end{aligned}
\end{equation}

From now on, let $u\in V(G)$ has the minimum degree $\delta$ in $G$. Put $Q_u=N_G(u)\cup\{u\}$ and $R_u=V(G)\setminus Q_u$. For $v\in R_u$ write
\[
 b_v=|N_G(v)\cap Q_u|,\qquad c_v=d_G(v)+b_v.
\]
Since $uv\notin E(G)$, $b_v=|N_G(u)\cap N_G(v)|$. By Lemma~\ref{lem:weight}, \eqref{eq:pair} and $d_G(u)\le d_G(v)$, every edge $ij$ mapped to $uv$ in a copy of $H$ in $G+uv$ satisfies
\begin{equation}\label{eq:local}
 b_v\ge|N_H(i)\cap N_H(j)|\ge 10,\qquad 48\le \wt(ij)\le d_G(v)+1+b_v=c_v+1.
\end{equation}
Since $G$ is $H$-saturated, such a copy exists for every $v\in R_u$. In particular, $b_v\ge 10$ and $c_v\ge 47$.

Write $e_G(R_u,Q_u)$ for the number of edges between $R_u$ and $Q_u$. The degree sum over $R_u$ is $2e(G[R_u])+e_G(R_u,Q_u)$, and $\sum_{v\in R_u} b_v=e_G(R_u,Q_u)$. It follows that
\begin{equation}\label{eq:count}
 \begin{aligned}
 2e(G)&=2e(G[Q_u])+2e(G[R_u])+2e_G(R_u,Q_u)\\
      &=2e(G[Q_u])+\sum_{v\in R_u}c_v.
 \end{aligned}
\end{equation}

Call $v\in R_u$ \emph{tight} if $c_v=47$, and \emph{good} if $v$ and all its neighbors in $R_u$ are tight. For a tight vertex $v$, both ends of the weight inequality in \eqref{eq:local} are $48$. Thus in every copy of $H$ in $G+uv$, the edge $ij$ mapped to $uv$ satisfies
\begin{equation}\label{eq:equal}
 \wt(ij)=48,\qquad \max\{d_H(i),d_H(j)\}=d_G(v)+1,\qquad |N_H(i)\cap N_H(j)|=b_v.
\end{equation}
Indeed, a strict inequality in either of the two bounds in \eqref{eq:pair} would make the weight inequality strict.

\begin{lemma}\label{lem:types}
Suppose that there is at least one tight vertex in $R_u$. Then exactly one of the following holds for all tight vertices $v$ and all embeddings $f\colon H\hookrightarrow G+uv$.
\begin{enumerate}
\item[\textup{(I)}] $f$ maps $ab$ to $uv$. Then $d_G(v)=37$, $b_v=10$ and $\delta=37$. The sets $N_G(v)\cap Q_u$ and $N_G(v)\cap R_u$ induce $K_{10}$ and $K_{27}$, respectively.
\item[\textup{(II)}] $f$ maps some edge $st$ to $uv$, where $s\in W\cup\{z\}$ and $t\in (X\setminus\{a\})\cup(Y\setminus\{b\})$. Then $d_G(v)=36$ and $b_v=11$.
\end{enumerate}
\end{lemma}
\begin{proof} Let $v$ be a tight vertex in $R_u$.
Lemma~\ref{lem:weight} and \eqref{eq:equal} give the two possibilities and the values of $d_G(v)$ and $b_v$. Since $b_v$ is fixed and the two cases have different codegrees, the type of $v$ is independent of the copy. In type~(I), both endpoints of $ab$ have degree $38$ in $H$. Hence $38\le \delta+1\le d_G(v)+1=38$, giving $d_G(v)=\delta=37$.

In this case the image of $S$ exhausts the ten neighbors of $v$ in $Q_u$. The other $27$ vertices of the clique $A$ or $B$ containing the preimage of $v$ are adjacent to it and distinct from the other endpoint of $ab$. Their images are neighbors of $v$ in $G$ and, by injectivity, cannot be among the images of $S$. Thus they lie in $R_u$. Since $d_G(v)-b_v=27$, their images exhaust that neighborhood. Neither clique uses the new edge, so both are present in $G$.

All tight vertices have the same type, since type~(I) forces minimum degree $37$ and type~(II) requires a vertex of degree $36$.
\end{proof}

\begin{lemma}\label{lem:II}
If the tight vertices have type~\textup{(II)}, at most $26$ vertices are good.
\end{lemma}
\begin{proof}
Let $v$ be good and have type~\textup{(II)}. Then $d_G(v)=36$. Fix a copy of $H$ in $G+uv$ in which $st$ maps to $uv$. By symmetry take $t\in X\setminus\{a\}$. The common neighbors of $s,t$ in $H$ are
\begin{equation}\label{eq:common}
 (S\setminus\{s\})\cup(X\setminus\{t\}).
\end{equation}
Their images exhaust the $11$ neighbors of $v$ in $Q_u$.

The equality for $\max\{d_H(s),d_H(t)\}$ alone does not determine which endpoint maps to $v$. If $s$ maps to $v$, the image of $b$ is adjacent to $v$ in $G$ since $bs\in E(H)$ and $b$ is not an endpoint of $st$. It lies in $R_u$; otherwise it would be a twelfth neighbor of $v$ in $Q_u$, distinct from all the images in \eqref{eq:common}. Its degree in $G$ is at least $d_H(b)=38$, so it cannot be tight. This contradicts the goodness of $v$ and also excludes the possibility that $s=z$ maps to $v$.

Thus $t$ maps to $v$. All neighbors of $v$ in $Q_u$ are accounted for, so the $25$ vertices of $A\setminus X$ map into $R_u$. Their images form a clique and exhaust the $36-11=25$ neighbors of $v$ in~$R_u$.

Since $v$ is good, each of these neighbors is tight and hence has degree $25$ in $G[R_u]$ by Lemma~\ref{lem:types}. Together with $v$ they form a $K_{26}$. Each of its vertices already has $25$ neighbors in the clique, so no edge of $G[R_u]$ leaves it. The clique is a component of $G[R_u]$, and all its vertices are good.

Suppose two such components exist. Add an edge $xy$ between them and fix an embedding of $H$ in $G+xy$. Both endpoints now have degree $37$ and have at most $11$ common neighbors, all in $Q_u$. By \eqref{eq:pair} and Lemma~\ref{lem:weight}, the edge mapped to $xy$ has weight exactly $37+11=48$. It cannot be $ab$ since $d_H(a)=d_H(b)=38$. Thus it is some $st$, where $s\in W\cup\{z\}$ and $t\in (X\setminus\{a\})\cup(Y\setminus\{b\})$. By symmetry, assume that $t\in X\setminus\{a\}$ and that $s$ maps to $x$.

The images of the $11$ vertices in \eqref{eq:common} exhaust the neighborhoods of both $x$ and $y$ in $Q_u$. The image of $b$ is adjacent to $x$ in $G$ and distinct from these $11$ images, so it lies in $R_u$. Its degree in $G$ is at least $38$, contradicting the goodness of $x$. Thus at most one such component exists.
\end{proof}

\begin{lemma}\label{lem:I}
If the tight vertices have type~\textup{(I)} and more than $56$ vertices are good, then $G\cong J_m$ for some $m$.
\end{lemma}
\begin{proof}
By Lemma~\ref{lem:types}, a good vertex and its neighbors in $R_u$ induce a $K_{28}$. Each vertex of this clique is tight and has degree $37-10=27$ in $G[R_u]$. Thus no edge of $G[R_u]$ leaves the clique, so it is a component in $G[R_u]$ and all its vertices are good. If there are more than $56$ good vertices, we can choose three such components.

For vertices $v,w$ in different chosen components, $vw$ is missing and all common neighbors lie in $Q_u$. There are at most ten, since $b_v=b_w=10$. By \eqref{eq:pair}, Lemma~\ref{lem:weight} and the fact that $ab$ is the only edge of codegree at most ten, every embedding of $H$ in $G+vw$ maps $ab$ to $vw$. The image of $S$ equals both $N_G(v)\cap Q_u$ and $N_G(w)\cap Q_u$. Comparing two vertices in the same component with a fixed vertex in another shows that all vertices of the three components have the same neighborhood $P$ in $Q_u$. This set induces a $K_{10}$ in $G$.

Let $K$ be one of these components. For every $t\in V(K)$, we have
\[
 N_G(t)=(V(K)\setminus\{t\})\cup P.
\]
Take any $v\notin V(K)\cup P$, allowing $v\in Q_u\setminus P$. The displayed equality for all $t\in V(K)$ shows that $v$ has no neighbor in $V(K)$. Fix any $t\in V(K)$. Then $tv$ is missing and $N_G(t)\cap N_G(v)\subseteq P$. Again, every embedding of $H$ in $G+tv$ maps $ab$ to $tv$, and
\[
 10=|N_H(a)\cap N_H(b)|\le |N_G(t)\cap N_G(v)|\le |P|=10.
\]
The image of $S$ is exactly $P$, so $v$ is adjacent to all vertices of $P$. Fix such an embedding $f$ and assume by symmetry that $f(a)=t$ and $f(b)=v$. Since $B\cap S=\emptyset$ and $a\notin B$, the image $f(B)$ is disjoint from $P=f(S)$ and does not contain $t$. Hence $f(B)$ is a $K_{28}$ containing $v$ in $G-P$, as it does not use the added edge $tv$.

It follows that every vertex of $P$ is universal and that $28$-cliques cover $G-P$. The three chosen components remain components of $G-P$, as all their external neighbors lie in $P$. Lemma~\ref{lem:cover} now gives $G\cong J_m$.
\end{proof}

\begin{proof}[Proof of Theorem~\ref{thm:main}]
Let $G$ be any $H$-saturated graph of order $n$, with the notation above. If $\delta\ge48$, the degree sum gives $2e(G)\ge48n$. If $\delta\le47$, then $|Q_u|=\delta+1\le48$, and \eqref{eq:local} and \eqref{eq:count} yield
\[
 2e(G)\ge47|R_u|\ge47(n-48).
\]
Thus $2\sat(n,H)\ge47(n-48)$ for every $n$, so $\liminf_{n\to\infty}\sat(n,H)/n\ge47/2$.

Now let $m\ge4$, and let $P$ be the ten universal vertices of $J_m$. Every component of $J_m-P$ has order $28$, so Lemma~\ref{lem:delete} and \eqref{eq:delete} imply that $J_m$ is $H$-free. Every nonedge of $J_m$ has its endpoints in distinct components of $J_m-P$. After adding it, map $A,B$ onto these components with $ab$ on the new edge. Map $S$ onto $P$ and place $C,D$ in two further components. All required edges are present since each vertex of $P$ is universal. Thus $J_m$ is $H$-saturated. Note that $|V(J_m)|=10+28m$. For $n=10+28m$ we obtain
\begin{equation}\label{eq:upper}
 2\sat(n,H)\le 2e(J_m) =10\cdot9+2\cdot10\cdot28m+28\cdot27m =47n-380.
\end{equation}
Dividing \eqref{eq:upper} by $2n$ and letting $m\to\infty$ gives the reverse inequality for the lower limit. Hence $\liminf_{n\to\infty}\sat(n,H)/n=47/2$.

Finally, suppose that $n\not\equiv10\pmod{28}$. Then $G$ is not isomorphic to any $J_m$. If there is no tight vertex, none is good. Suppose that there is at least one tight vertex in $R_u$.
Lemma~\ref{lem:types} gives a common type. In type~\textup{(I)} there are at most $56$ good vertices by Lemma~\ref{lem:I}, and in type~\textup{(II)} at most $26$ by Lemma~\ref{lem:II}.

Put $\rho=\sum_{v\in R_u}(c_v-47)$. By \eqref{eq:local}, each summand is a nonnegative integer, positive precisely when $v$ is not tight. Since $d_G(v)=d_{G[R_u]}(v)+b_v$, we have $d_{G[R_u]}(v)=c_v-2b_v$. For each non-tight $v$, using $b_v\ge10$ gives
\[
 1+d_{G[R_u]}(v) =1+c_v-2b_v \le28+(c_v-47)\le29(c_v-47).
\]
Each vertex of $R_u$ that is not good is either itself non-tight or adjacent in $R_u$ to a non-tight vertex. Hence the closed neighborhoods in $G[R_u]$ of the non-tight vertices cover at least $|R_u|-56$ vertices. Counting a vertex more than once can only increase the sum, so
\[
 |R_u|-56\le \sum_{\substack{v\in R\\c_v>47}}\bigl(1+d_{G[R_u]}(v)\bigr) \le29\rho.
\]
For $\delta\le47$ we have $|R_u|\ge n-48$. Substituting $\rho\ge(|R_u|-56)/29$ in \eqref{eq:count} gives
\[
 \begin{aligned}
 2e(G)&=2e(G[Q_u])+47|R_u|+\rho\\
 &\ge47|R_u|+\frac{|R_u|-56}{29}\\
 &\ge47(n-48)+\frac{n-104}{29} =\left(47+\frac1{29}\right)n-O(1).
 \end{aligned}
\]
For $\delta\ge48$ the same bound follows from $2e(G)\ge48n$. Taking the minimum over $G$ and dividing by $2n$ yields
\[
 \frac{\sat(n,H)}n\ge\frac{47}{2}+\frac1{58}-O(1/n) \qquad(n\not\equiv10\pmod{28}).
\]
There are infinitely many such orders, so $\limsup_{n\to\infty}\sat(n,H)/n\ge\frac{47}{2}+\frac{1}{58}$.
\end{proof}

The congruence condition only served to exclude graphs of the form $J_m$. Every other $H$-saturated graph satisfies $2e(G)\ge(47+1/29)n-O(1)$. For $n=10+28m$ with $m$ sufficiently large, this exceeds $2e(J_m)=47n-380$. Hence $\sat(n,H)=(47n-380)/2$, and $J_m$ is the unique extremal graph up to isomorphism.

\section*{Acknowledgement}
This research is supported by the National Natural Science Foundation of China (Grant
12571372) and Beijing Natural Science Foundation (Grant 1262010).

\section*{Declaration of competing interest}
The authors declare that they have no known competing financial interests or personal relationships that could have appeared to influence the work reported in this paper.

\section*{Data availability}
No data was used for the research described in the article.

\section*{Declaration of AI use}
The authors used AI tools for preliminary research assistance and auxiliary computations. All proofs and calculations have been checked by the authors, who take full responsibility for their correctness.
\end{document}